\documentclass[11pt,letterpaper]{article}
\usepackage[margin=1in]{geometry}
\usepackage[T1]{fontenc}
\usepackage{lmodern}
\usepackage{amsmath,amssymb,amsthm}
\usepackage{microtype}
\usepackage[hidelinks]{hyperref}

\newtheorem{theorem}{Theorem}[section]
\newtheorem{lemma}[theorem]{Lemma}
\newtheorem{proposition}[theorem]{Proposition}
\newtheorem{corollary}[theorem]{Corollary}
\theoremstyle{definition}
\newtheorem{definition}[theorem]{Definition}
\theoremstyle{remark}
\newtheorem{remark}[theorem]{Remark}
\theoremstyle{plain}
\newtheorem{mainthm}{Theorem}

\DeclareMathOperator{\dl}{dl}
\DeclareMathOperator{\cd}{cd}
\DeclareMathOperator{\cl}{cl}

\newcommand{\Lp}{\mathcal L_p}
\newcommand{\Cp}{\mathcal C_p}
\newcommand{\F}{\mathbb F_p}
\newcommand{\ad}{\operatorname{ad}}
\newcommand{\bs}[1]{\beta^{(#1)}}
\newcommand{\as}[1]{\alpha^{(#1)}}

\title{A logarithmic Taketa bound for normally monomial
  \(p\)-groups of maximal class}
\author{Thomas Michael Keller\\[2pt]
  \small Department of Mathematics, Texas State University\\
  \small 601 University Drive, San Marcos, TX 78666, United States of America\\
  \small \href{mailto:keller@txstate.edu}{keller@txstate.edu}}
\date{}
\begin{document}
\maketitle
\vspace{-2em}
\begin{abstract}
Let \(G\) be a finite normally monomial \(p\)-group of maximal class. We prove that
\[
                 \dl(G)\le 4\log_2 |\cd(G)|+14,
\]
where \(\dl(G)\) denotes the derived length of \(G\) and \(\cd(G)\) its set of
irreducible character degrees. Thus a logarithmic version of the Taketa bound
holds for this class of groups. We use the reduction to Lie algebras of
maximal class over fields of prime order introduced by Keller, Ragan and
Tims. Two new ingredients are a determinant argument over a rational function
field, which controls the distribution of nonzero coefficients on a fixed
diagonal of the structure constants, and a mixed-diagonal Jacobi identity
which controls the interaction between different diagonals. Together they
give a polynomial bound on the ratio of the dimension of a suitable
maximal-class Lie subalgebra to the index of its first nonzero tail
commutator ideal. The logarithmic bound follows.
\end{abstract}


\section{Introduction}

A well-known result of Taketa asserts that if \(G\) is a finite monomial
group, then \(\dl(G)\le |\cd(G)|\). In particular, this holds if \(G\)
is a finite \(p\)-group. The question of the extent to which the Taketa
bound can be improved has led to the conjecture that there are universal
constants \(c_1,c_2\) such that
\[
             \dl(G)\le c_1\log |\cd(G)|+c_2
\]
for every finite solvable group \(G\). The problem for \(p\)-groups is
central to this question (see, for instance, \cite{KellerIII,KRT}).

In \cite{KRT} the author, together with D.~Ragan and G.~T.~Tims, suggested
studying the problem for normally monomial \(p\)-groups of maximal class.
Recall that a group is normally monomial if each of its irreducible
characters is induced from a linear character of a normal subgroup. A
\(p\)-group of order \(p^n\) is of maximal class if it has nilpotence
class \(n-1\). Although both hypotheses are quite restrictive, the class
contains groups of arbitrarily large derived length, as shown by
Kov\'acs and Leedham-Green \cite{KLG}, and so it is natural to ask for a
logarithmic bound for this class.

In \cite[Corollary~3.12]{KRT} it was shown that for such a group \(G\),
\[
             \dl(G)\le\frac12|\cd(G)|+\frac{11}{2}.
\]
This was improved by Bonner and Wilson \cite[Corollary~17]{BW} to
\[
             \dl(G)\le\frac25|\cd(G)|+5.
\]
Their work develops the Lie algebra approach of \cite{KRT} and builds
on identities considered by Wilson in an unpublished note \cite{Wilson}.
Bonner \cite[Corollary~3.12]{Bonner} also obtained a logarithmic bound
under an additional hypothesis on the gaps between consecutive character
degree exponents. The unrestricted logarithmic bound for the class in
question is the subject of the present paper.

\begin{mainthm}\label{thm:group}
Let \(G\) be a finite normally monomial \(p\)-group of maximal class. Then
\[
             \dl(G)\le 4\log_2 |\cd(G)|+14.
\]
\end{mainthm}

We will in fact prove a result for a class \(\Lp\) of Lie algebras
obtained by strengthening \cite[Definition~3.2]{KRT} by one
explicit commutator inclusion. This is the inclusion satisfied by
the Lie algebras arising from the groups used in the reduction. If \(L\in\Lp\), denote its
usual series by \(L=L_1>L_2>\cdots>L_{n+1}=0\), and put
\[
                s(L)=|\{L_i':1\le i\le n\}|.
\]
(The precise definition of \(\Lp\) and of this series is recalled in
Section~2.)

\begin{mainthm}\label{thm:lie}
Let \(p\) be a prime and \(L\in\Lp\). Then
\[
               \dl(L)\le 4\log_2 s(L)+11.
\]
\end{mainthm}

The point of Theorem~\ref{thm:lie} is that it is a statement entirely
about Lie algebras, with no hypothesis concerning the normal
monomiality of the corresponding groups. This property is needed only
in relating \(s(L)\) to the number of character degrees.

Here is an outline of the proof. In an adapted basis of \(L\), we
arrange the structure constants according to the difference between
the output index and the sum of the input indices, which we call
the \emph{shift} of a structure constant. A fixed shift gives a
collection of coefficients that we call a diagonal. Section~3 studies
the smallest shift occurring in a Lie algebra. The basic idea is
that a long gap between nonzero coefficients on this diagonal
would give a nonzero polynomial of small degree with too many roots.
Thus the dimension cannot be very large compared with the
location of a nonzero coefficient on the smallest diagonal.

The difficulty is that, when we enlarge a central quotient one
dimension at a time, a new, smaller shift may occur. Section~4
shows that either such a change happens early, or it happens late
and forces a further decrease almost immediately. Section~5 combines
these observations to bound the dimension of an appropriate subalgebra
relative to the location of its first nonzero tail commutator.
This is enough for the logarithmic estimate, since successive derived
algebras move at least twice as far along the series. Finally,
Section~6 deduces Theorem~\ref{thm:group}.

All logarithms used in the estimates below are to base two.

\section{The reduction to Lie algebras}

We briefly recall the relevant results of \cite[Sections~2 and~3]{KRT}
and \cite[Section~2]{BW}. Suppose that \(G\) is a group of maximal
class of order \(p^n\), and, for \(n\ge4\), set
\[
 G_0=G,\qquad G_1=C_G(\gamma_2(G)/\gamma_4(G)),\qquad
 G_i=\gamma_i(G)\quad(2\le i\le n).
\]
Here \(\gamma_i(G)\) are the terms of the lower central series.
If \(G\) is normally monomial, then \cite[Corollary~2.6]{KRT} gives
\begin{equation}\label{eq:cd}
             |\cd(G)|=|\{G_i':0\le i\le n\}|.
\end{equation}
See also \cite[Theorem~1]{BW} and \cite[Corollary~3.9]{Bonner}.

Let \(\Cp\) be the class of maximal-class \(p\)-groups of positive
degree of commutativity, exponent \(p\), and nilpotence class less than
\(p\), as in \cite{BW}. By the Lazard correspondence \cite{Lazard},
these groups correspond to Lie algebras in the following class.
We impose a slightly stronger definition than
\cite[Definition~3.2]{KRT}, as explained below.

\begin{definition}\label{def:L}
For a prime \(p\), let \(\Lp\) be the class of Lie algebras \(L\) over
\(\F\) with a basis \(e_1,\ldots,e_n\), where \(n\le p\), such
that, on putting
\[
 L_i=\langle e_i,\ldots,e_n\rangle\quad(1\le i\le n),
 \qquad L_j=0\quad(j>n),
\]
we have
\[
 \begin{split}
 [L,L_i]&=[e_1,L_i]=L_{i+1}\quad(i\ge2),\\
 [L_i,L_j]&\subseteq L_{i+j}\quad(i,j\ge2).
 \end{split}
\]
\end{definition}

The second condition is essential. It was asserted as a consequence
of the first in \cite[Definition~3.2 and Remark~3.3]{KRT}, but
does not follow in general. For example, for \(p\ge7\), take a six-dimensional
algebra with \([e_1,e_i]=e_{i+1}\) for \(2\le i\le5\),
\([e_2,e_5]=e_6\), \([e_3,e_4]=-e_6\), and all other brackets
zero (up to antisymmetry). This satisfies Jacobi and the first
condition, but \([L_3,L_4]=L_6\not\subseteq L_7=0\).
For the groups in \(\Cp\), the second condition follows from
positive degree of commutativity: under the Lazard correspondence
\(G_i\) corresponds to \(L_{i+1}\), and
\([G_i,G_j]\le G_{i+j+1}\) for \(i,j\ge1\).
Thus this correction does not change the class of groups to which
we apply the result.

We refer to a basis with \([e_1,e_i]=e_{i+1}\) for \(2\le i\le n\)
as an adapted basis, where \(e_{n+1}=0\). By choosing \(e_2\) and then
successively defining \(e_{i+1}=[e_1,e_i]\), we may and shall assume that
the basis in Definition~\ref{def:L} is adapted.

The following elementary properties of \(\Lp\) will be used
throughout (cf.\ \cite[Remark~3.3]{KRT}).
\begin{equation}\label{eq:tails}
 \begin{split}
 [L_i,L_j]&\subseteq L_{i+j}\quad(i,j\ge2),\\
 L_i'&=[L_i,L_{i+1}]\subseteq L_{2i+1}\quad(i\ge2).
 \end{split}
\end{equation}
Each \([L_i,L_j]\) with \(i,j\ge2\) is either zero or some \(L_k\).
The first inclusion is part of our definition. The equality
\(L_i'=[L_i,L_{i+1}]\) follows by writing
\(L_i=\langle e_i\rangle+L_{i+1}\); the remaining inclusion
then follows from the first. The assertion about the form of a
nonzero bracket space follows from its invariance under \(\ad e_1\):
the restriction of \(\ad e_1\) to \(L_2\) is a single
nilpotent Jordan block. If an invariant subspace contains a vector
whose first nonzero coordinate is at index \(k\), that vector
and its successive images span \(L_k\). Taking the smallest such
index shows the invariant subspace must be a tail. In particular, \(L_i'\) is a tail for each \(i\).
For \(L\) nonabelian, \(L'=L_3\).

We will also use the following two observations. In (a) the two
defining conditions pass to the quotient. In (b) the commutator
inclusion follows from the reindexing: for \(i,j\ge2\),
\([M_i,M_j]\subseteq L_{2t+i+j-4}\subseteq M_{i+j}\),
where tails past the end are understood to be zero.
\begin{enumerate}
\item[(a)] If \(2\le j\le n\), then \(L/L_{j+1}\in\Lp\) with
the induced adapted basis, and
\[
                           s(L/L_{j+1})\le s(L).
\]
\item[(b)] If \(2\le t\le n\), the subalgebra
\[
                  M=\langle e_1,e_t,\ldots,e_n\rangle
\]
belongs to \(\Lp\), with adapted basis \(e_1,e_t,\ldots,e_n\).
For its own series, \(M_i=L_{t+i-2}\) for \(i\ge2\), and
\[
                           s(M)\le s(L).
\]
Indeed, if \(L\) is nonabelian, \(L'=L_3\) is distinct
from all \(L_i'\) for \(i\ge2\), since the latter lie in
\(L_5\). All the \(M_i'\) for \(i\ge2\) are among these
latter ideals, and \(M'\) adds at most one more. If \(L\) is
abelian there is nothing to prove.
\end{enumerate}

For a group \(Q\in\Cp\), let \(L\in\Lp\) be the corresponding Lie
algebra. The Lazard correspondence identifies the series \(Q_i\) with
\(L_{i+1}\), preserves their commutator ideals and preserves derived
length. In particular, if \(Q\) is normally monomial, then
\begin{equation}\label{eq:lazard}
              \dl(Q)=\dl(L),\qquad |\cd(Q)|=s(L)
\end{equation}
by \eqref{eq:cd}.

The reduction from groups outside \(\Cp\) will be completed in Section~6
using \cite[Corollary~17 and its proof]{BW}. Thus our main task is to
prove Theorem~\ref{thm:lie}.

\section{An estimate for the smallest shift}

Throughout this section, let \(L\in\Lp\) have an adapted basis of
length \(n\). In view of \eqref{eq:tails}, for \(i,j\ge2\) we can
write
\begin{equation}\label{eq:struct}
                  [e_i,e_j]=\sum_{g\ge0}\bs{g}_{i,j}e_{i+j+g}.
\end{equation}
Coefficients with output index beyond \(n\) are not needed and will
be taken as zero when extracting an existing coefficient. For each
\(g\), set \(\as{g}_i=\bs{g}_{i,i+1}\). We call \(g\) a \emph{shift},
and say that \(i\) is active on the \(g\)-diagonal if
\(\as{g}_i\ne0\).

The derivation identity for \(\ad e_1\) gives
\begin{equation}\label{eq:diff}
 \bs{g}_{i,j+1}=\bs{g}_{i,j}-\bs{g}_{i+1,j}
\end{equation}
when the output index of the left hand side does not exceed \(n\).
In other words, the derivation \(\ad e_1\) relates neighboring
coefficients along each shift separately. It follows that the
adjacent brackets \([e_i,e_{i+1}]\) determine all of the coefficients.
More precisely, for \(i<j\) we have
(cf.\ \cite[Lemma~3.7]{KRT})
\begin{equation}\label{eq:binom}
 \bs{g}_{i,j}
 =\sum_{k=i}^{\lfloor(i+j-1)/2\rfloor}
     (-1)^{k-i}\binom{j-k-1}{k-i}\as{g}_k.
\end{equation}
We use the convention that a binomial coefficient with nonnegative
upper argument is zero when the lower argument is negative or exceeds
the upper argument. To prove \eqref{eq:binom}, induct on \(j-i\),
starting with \(j=i+1\). Substitute the formulas for
\(\beta^{(g)}_{i,j}\) and \(\beta^{(g)}_{i+1,j}\) into
\eqref{eq:diff}; Pascal's identity combines the two binomial
coefficients into the coefficient for \(\beta^{(g)}_{i,j+1}\).
The term with equal inputs is zero. This also shows that if a
shift occurs in the algebra, it occurs among the adjacent brackets.

We note another consequence of \eqref{eq:binom}. For \(i\ge2\),
if \(L_i'\ne0\), the lowest output index of a nonzero bracket
in \(L_i\) is attained by an adjacent bracket \([e_k,e_{k+1}]\)
with \(k\ge i\). Every other nonzero bracket has first output
index at least this minimum. Indeed, a summand in
\eqref{eq:binom} can only contribute if \(2k+1+g\le i'+j'+g\)
for the inputs \(i',j'\ge i\). Thus an adjacent bracket has
a nonzero coefficient at an output no later than that of the
given coefficient. The converse follows by taking the adjacent
bracket itself.

If \(L_2'\ne0\), there is a smallest shift \(g\) occurring in \(L\).
In this case, any active index \(i\) on this diagonal satisfies
\begin{equation}\label{eq:activeideal}
                       L_i'=L_{2i+1+g}.
\end{equation}
Indeed, among distinct inputs from \(L_i\) the smallest possible
sum is \(2i+1\), and all shifts are at least \(g\). The
adjacent bracket \([e_i,e_{i+1}]\) attains this bound.
Since \(L_i'\) is a tail, equality follows. It follows at once that there are at most \(s(L)\) active indices on the
smallest-shift diagonal.

\begin{remark}[A small example]\label{rem:example}
Take \(p\ge11\) and an adapted basis of length 10. Set all adjacent
coefficients equal to zero except
\[
 \alpha_2^{(4)}=1,\qquad \alpha_4^{(1)}=1.
\]
Formula \eqref{eq:binom} then gives the following nonzero brackets
with increasing inputs in \(L_2\):
\[
\begin{array}{c|c|c}
\text{shift}&\text{input pair}&\text{output}\\ \hline
4&(2,3)&e_9\\
4&(2,4)&e_{10}\\
1&(2,7)&e_{10}\\
1&(3,6)&-e_{10}\\
1&(4,5)&e_{10}
\end{array}
\]
Here every bracket of two tail elements lies in \(L_9\), which
commutes with \(L_2\); Jacobi for three tail elements is automatic.
For triples involving \(e_1\) it follows from the derivation
identity (or directly from the displayed table). This is therefore
an algebra in \(\Lp\).

The active indices are 2 on the shift-4 diagonal and 4 on the
shift-1 diagonal. Notice that an active index refers only to
an adjacent bracket; the other brackets at the same shift are
determined from it by \eqref{eq:binom}.
\end{remark}

We now obtain an estimate on gaps between these active indices. The
use of a number of Jacobi identities at once, rather than a single
identity, is important here.

\begin{lemma}[Casoratian criterion]\label{lem:casoratian}
Let \(K\) be a field with automorphism \(\sigma\) and fixed field
\(K^\sigma\). If \(f_1,\ldots,f_t\in K\) are linearly independent
over \(K^\sigma\), then
\[
 \det(\sigma^j(f_\nu))_{0\le j<t,\,1\le\nu\le t}\ne0.
\]
\end{lemma}

\begin{proof}
Induct on \(t\), the case \(t=1\) being clear. Divide row \(j\)
by \(\sigma^j(f_1)\), then subtract consecutive rows
(from bottom to top). Expansion along the first column reduces
the assertion to the determinant for the \(t-1\) elements
\(\sigma(f_\nu/f_1)-f_\nu/f_1\), \(\nu>1\). These differences
are independent over the fixed field: any dependence among them
would give a fixed-field linear combination of the ratios
\(f_\nu/f_1\) that itself belongs to the fixed field, contradicting
the independence of the original elements. The induction hypothesis
finishes the proof.
\end{proof}

The next lemma is the linear algebra needed in the proof of the gap
estimate. Its assumptions may look technical, but its role is simple:
it says a certain binomial-coefficient system cannot hold at too
many successive integers. We use a polynomial determinant of degree
at most \(t^2\), which the system would force to have \(t^2+1\)
distinct roots.

\begin{lemma}\label{lem:binomial-system}
Let \(t\ge1\), \(g\ge0\), \(T=t^2+t+1\), and let
\(r\ge T+2\) with \(3r+2g+1\le p\). Put \(m=2r+1+g\).
Let \(2\le k_1<\cdots<k_t=r\) and \(c\in\F\). For
\[
 q_k(X)=(X+g)(m-k-1)-c(k-X),
\]
there is no vector \((u_1,\ldots,u_t)\in\F^t\) with \(u_t\ne0\)
satisfying
\begin{equation}\label{eq:system}
 \sum_{\nu=1}^t u_\nu q_{k_\nu}(i)
     \binom{m-k_\nu-1}{k_\nu-i}=0\quad (2\le i\le T).
\end{equation}
\end{lemma}

\begin{proof}
For a nonnegative integer \(j\), write
\[
 (x)_{\underline j}=x(x-1)\cdots(x-j+1),
 \qquad (x)^{\overline j}=x(x+1)\cdots(x+j-1),
\]
where the empty product equals 1. In the rational function field
\(K=\F(X)\), let \(\sigma\) be the automorphism induced by
\(X\mapsto X+1\). Its fixed field is
\(K^\sigma=\F(X^p-X)\). Indeed, the latter is contained in the
fixed field, and \([K:\F(X^p-X)]=p\) since \(X\) satisfies a
polynomial of degree \(p\) over it and the \(p\) translations
\(X\mapsto X+a\), \(a\in\F\), are distinct automorphisms fixing
it.

Our aim is to replace the binomial coefficients by rational
functions of \(X\). For \(i\le k\le r\), the ratio
\[
 \frac{\binom{m-k-1}{k-i}}{\binom{m-r-1}{r-i}}
 =\frac{(m-k-1)!}{(m-r-1)!}
  \frac{(r-i)_{\underline{r-k}}}
       {(m-2r+i)^{\overline{2(r-k)}}}
\]
follows by expanding the factorials. Removing the constant
factor and replacing \(i\) by \(X\) gives the function
\(R_k(X)\) below. This normalization permits us to compare
successive rows using the automorphism \(\sigma\).
All the factorials in the displayed ratio have arguments less
than \(p\).
For each of the selected indices \(k\), consider the functions
\[
 R_k(X)=\frac{(r-X)_{\underline{r-k}}}
                 {(m-2r+X)^{\overline{2(r-k)}}},
 \qquad U_k(X)=q_k(X)R_k(X).
\]
We claim that the \(U_{k_\nu}\) are linearly independent over
\(K^\sigma\). Multiply them by the common denominator
\[
                     d(X)=(m-2r+X)^{\overline{2(r-k_1)}}.
\]
The resulting polynomials have degree at most \(2(r-k_1)+1<p\).
They are linearly independent over \(\F\): their evaluation matrix
at the points \(k_1,\ldots,k_t\) is triangular with nonzero diagonal.
In fact, \(R_k(k')=0\) if \(k'>k\), whereas \(R_k(k)\ne0\)
and
\[
                    q_k(k)=(k+g)(m-k-1)\ne0.
\]
All the denominator factors in these evaluations lie between 1 and
\(p-1\), using \(m+r\le3r+2g+1\le p\).
Finally, the elements \(1,X,\ldots,X^{p-1}\) are a basis of \(K\)
over \(K^\sigma\). Thus linear independence over \(\F\) of
polynomials of degree less than \(p\) implies their linear
independence over \(K^\sigma\), proving the claim.

Lemma~\ref{lem:casoratian} now says that the determinant
of the matrix \((\sigma^j(U_{k_\nu}))\) is nonzero.
Its entries are rational functions of potentially large degree.
The next normalization is what makes the degree bound independent
of \(r\). Divide column \(\nu\) by \(R_{k_\nu}(X)\). The ratio
of the shifted and unshifted rational functions has a common row
factor, as the following identity shows.

Using the identity
\[
 \frac{R_k(X+j)}{R_k(X)}=
 \frac{(k-X)_{\underline j}}{(m-2k+X)^{\overline j}}
 \frac{(m-2r+X)^{\overline j}}{(r-X)_{\underline j}},
\]
we may divide row \(j\) by
\((m-2r+X)^{\overline j}/(r-X)_{\underline j}\).
Since these operations only multiply the determinant by nonzero
rational functions, the matrix with entries
\begin{equation}\label{eq:matrix}
 E_{j,\nu}(X)=q_{k_\nu}(X+j)
           \frac{(k_\nu-X)_{\underline j}}
                {(m-2k_\nu+X)^{\overline j}}
 \quad (0\le j\le t-1)
\end{equation}
has nonzero determinant. Multiply column \(\nu\) by
\((m-2k_\nu+X)^{\overline{t-1}}\). Every entry of the resulting
matrix is a polynomial of degree at most \(t\), and so its determinant
\(P(X)\) is a nonzero polynomial of degree at most \(t^2\).

For each \(2\le i\le T-t+1\), apply \eqref{eq:system} at the
\(t\) consecutive integers \(i,i+1,\ldots,i+t-1\). The identity
\[
 \binom{m-k-1}{k-i-j}
 =\binom{m-k-1}{k-i}
      \frac{(k-i)_{\underline j}}{(m-2k+i)^{\overline j}}
\]
holds here, including when both binomial coefficients are zero.
Indeed, all denominator factors lie between
\(m-2r+2=g+3\) and \(m-4+T-1<p\), since \(T\le r-2\).
If \(k<i\), both binomial coefficients are zero. These equations
give the matrix \eqref{eq:matrix} evaluated at \(i\) with the
unknown vector having components
\[
                  u_\nu\binom{m-k_\nu-1}{k_\nu-i}.
\]
This vector is not zero: for \(k_t=r\) we have
\(0\le r-i\le m-r-1<p\), so the binomial coefficient is
nonzero modulo \(p\), and \(u_t\ne0\). The matrix at \(i\)
thus has a nonzero vector in its kernel. Hence its determinant
vanishes; the same is true of \(P(i)\), since the column
multipliers have no poles. This holds for each of the
\(T-t=t^2+1\) indicated integers. They are distinct in \(\F\) since \(T<r<p\).
This contradicts \(\deg P\le t^2\).
\end{proof}

We can now return to the Lie algebra. Assuming a long gap will
make two Jacobi identities impose exactly the system in
Lemma~\ref{lem:binomial-system}. The first identity handles
small \(r\) directly; the second treats large \(r\). We write
out the coefficient calculations below so that the reader need
not reconstruct the Jacobi identities from the binomial system.

\begin{lemma}\label{lem:gap}
Let \(g\) be the smallest shift occurring in \(L\), let \(r\ge3\)
be active on the \(g\)-diagonal, and suppose that precisely \(t\)
indices on this diagonal up to and including \(r\) are active.
If \(n\ge3r+2g+1\), then there is an active index \(j\) such that
\[
                  r<j\le r+\left\lfloor
                        \frac{g+t^2+t+1}{2}\right\rfloor.
\]
\end{lemma}

\begin{proof}
Throughout the proof we suppress the superscript \((g)\) from the
coefficients. Put
\[
 T=t^2+t+1,\quad m=2r+1+g,\quad
 R=r+\left\lfloor\frac{g+T}{2}\right\rfloor.
\]
Suppose by way of contradiction that no index between \(r+1\)
and \(R\) is active (for outputs within the algebra), that is,
\(\alpha_k=0\) for \(r<k\le R\) whenever the coefficient exists, and write \(\alpha=\alpha_r\ne0\), \(b=\alpha_{r-1}\).

First consider the Jacobi identity
\[
 [[e_i,e_r],e_{r+1}]+[[e_r,e_{r+1}],e_i]
       +[[e_{r+1},e_i],e_r]=0,
\]
where \(2\le i\le\min\{T,r-1\}\). Extract its coefficient at
\(e_{i+2r+1+2g}\); the indicated output exists by the hypothesis on
\(n\). Because \(g\) is the smallest shift, only products of two
coefficients on the \(g\)-diagonal can contribute. In the first term,
the outer inputs are both greater than \(r\), and by
\eqref{eq:binom} the outer coefficient is zero, since its largest
possible adjacent index is at most
\(\lfloor(i+2r+g)/2\rfloor\le R\). In the third term the outer
coefficient \(\beta_{r,i+r+1+g}\) is \(\alpha\), again by
\eqref{eq:binom}. Thus the second term is
\(-\alpha\beta_{i,m}\) and the third is
\(\alpha\beta_{i,r+1}\). Cancelling \(\alpha\ne0\) gives
\begin{equation}\label{eq:jac1}
                       \beta_{i,m}=\beta_{i,r+1}.
\end{equation}
If \(r-1\le T\), take \(i=r-1\). Then the left hand side is
\(b-(r+g)\alpha\) and the right hand side is \(b\). Since
\(0<r+g<p\), this is a contradiction.

We may thus assume \(r\ge T+2\). For each \(2\le i\le T\), consider
the Jacobi identity for \(e_i,e_{r-1},e_{r+1}\) at output
\(e_{i+2r+2g}\). The same vanishing argument applies to the first
term (in the cyclic order \(i,r-1,r+1\)). The relevant coefficients of the remaining terms are
\[
 \beta_{r-1,r+1}=b,\qquad
 \beta_{r-1,i+r+1+g}=b-(i+g)\alpha.
\]
Thus, using \eqref{eq:jac1}, we get
\begin{equation}\label{eq:jac2}
           b\beta_{i,m-1}=(b-(i+g)\alpha)\beta_{i,m}.
\end{equation}

Let \(k_1<\cdots<k_t=r\) be the active indices up to \(r\). Put
\[
 c=b/\alpha,\quad
 q_k(X)=(X+g)(m-k-1)-c(k-X),\quad
 u_\nu=\frac{(-1)^{k_\nu}\alpha_{k_\nu}}{m-k_\nu-1}.
\]
Here \(0<r+g\le m-k_\nu-1<p\), so the denominators
are nonzero in \(\F\). To see how the binomial system arises,
rewrite \eqref{eq:jac2} as
\[
 (i+g)\beta_{i,m}=c(\beta_{i,m}-\beta_{i,m-1}).
\]
In \eqref{eq:binom} for these two coefficients only the active
indices up to \(r\) can contribute, by the assumed gap.
Using
\[
 \binom{a-1}{b}=\frac{a-b}{a}\binom{a}{b}
\]
with \(a=m-k-1\), \(b=k-i\), and cancelling the common
factor \((-1)^i\) gives \eqref{eq:system}.

The system just obtained is exactly \eqref{eq:system} in
Lemma~\ref{lem:binomial-system}, with \(u_t\ne0\).
The lemma gives the desired contradiction.
\end{proof}

\begin{corollary}\label{cor:dimension}
Let \(g\) be the smallest shift occurring in \(L\), and let \(r\ge3\)
be any active index on the \(g\)-diagonal. Put \(S=s(L)\). Then
\[
 n\le3r+2g+\frac32(S-1)(g+S^2+S+1).
\]
\end{corollary}

\begin{proof}
By \eqref{eq:activeideal}, there are at most \(S\) active indices on
the \(g\)-diagonal. Starting at \(r\), repeatedly apply
Lemma~\ref{lem:gap} as long as \(n\ge3r+2g+1\) holds with the current
active index in place of \(r\). Each step increases the active index
by at most \(\lfloor(g+S^2+S+1)/2\rfloor\), and there can be at most
\(S-1\) such steps. Thus we arrive at an active index \(v\) with
\[
 n\le3v+2g,\qquad
 v\le r+(S-1)\left\lfloor\frac{g+S^2+S+1}{2}\right\rfloor,
\]
which implies the result.
\end{proof}

\section{Changes of the smallest shift}

We now study the successive quotients of an arbitrary \(L\in\Lp\).
We may assume that \(L_2'\ne0\).

\begin{definition}
Consider, for \(2\le N\le n\), the quotient \(L/L_{N+1}\). For those
values of \(N\) for which the second tail of the quotient is
nonabelian, let \(g(N)\) be the smallest shift occurring in that
quotient. The values \(g(N)\) form a nonincreasing sequence. Write
\[
              g_1>g_2>\cdots>g_R
\]
for its distinct values, and
\[
                  N_1<N_2<\cdots<N_R
\]
for the dimensions in which the respective values first occur. We
call \((N_j,g_j)\) a record.
\end{definition}

At dimension \(N_j\), the only active index on the \(g_j\)-diagonal
is some \(r_j\), with
\begin{equation}\label{eq:rec}
                         N_j=2r_j+1+g_j.
\end{equation}
Indeed, by its first occurrence there is no nonzero coefficient on
that diagonal with output below \(N_j\), and by
\eqref{eq:binom} the shift must occur in an adjacent bracket. In
particular, its active index at this dimension is unique. We claim
that already in \(L\) we have
\begin{equation}\label{eq:recideal}
                          L_{r_j}'=L_{N_j}.
\end{equation}
For suppose that \(L_{r_j}'\) contains an element with smaller first
nonzero index. By the observation following \eqref{eq:binom}, this
would give a nonzero adjacent bracket at some \(k\ge r_j\) with
output below \(N_j\), necessarily of shift less than \(g_j\).
This contradicts the smallest-shift property at dimension \(N_j\).
The other inclusion follows from the adjacent bracket at \(r_j\)
and invariance under \(\ad e_1\). Thus
\begin{equation}\label{eq:records}
                              R\le s(L).
\end{equation}

Returning to the algebra of Remark~\ref{rem:example}, consider
its central quotients in increasing order of dimension.
In dimensions at most 8 there is no nonzero tail bracket. In
dimension 9 the first tail bracket appears, and we have the record
\((9,4)\), with active index 2. In dimension 10, shift 1 appears,
so we have a second record \((10,1)\), with active index 4.
The coefficient of shift 4 at output 10 does not create a record,
since it does not lower the minimum. The two records account for
the distinct ideals \(L_2'=L_9\) and \(L_4'=L_{10}\).
This illustrates the distinction between an active index (on one
diagonal) and a record (a new smallest shift in the sequence of
quotients).

The first estimate below gives a restriction on the dimension in
which the smallest shift can take its next value. We obtain two
possibilities: the change is either quite close to the preceding
record or it occurs only after a substantial interval.

\begin{lemma}\label{lem:dichotomy}
Suppose that consecutive records are
\[
             N_{\rm old}=2r+1+g,\qquad N=2u+1+h,\qquad g>h,
\]
where \(r\ge3\). Then either
\begin{equation}\label{eq:close}
                            N\le N_{\rm old}+h+1
\end{equation}
or
\begin{equation}\label{eq:far}
                            N\ge3r+g+h+1.
\end{equation}
\end{lemma}

\begin{proof}
Work in the quotient of dimension \(N\). The \(h\)-diagonal has just
one active index, \(u\), and its only nonzero coefficients have
output \(N\). Writing \(\eta=\as{h}_u\ne0\), equation
\eqref{eq:binom} gives
\[
 \bs{h}_{a,b}=(-1)^{u-a}\eta\quad(a+b=2u+1),
\]
where this formula also holds for reversed inputs by antisymmetry.

Consider a Jacobi identity for \(e_i,e_j,e_k\), where
\(i+j+k=N-g-h\). In the coefficient at output \(N\), a nonzero
inner bracket with shift below \(g\) cannot contribute, since
no shift below \(g\) has an output before dimension \(N\)
(the records are consecutive). Such an inner bracket is therefore
in the central tail \(\langle e_N\rangle\) in this quotient. An inner
bracket of shift above \(g\) cannot contribute either, since it
would require an outer shift below \(h\). Hence the coefficient
at output \(N\) gives precisely the mixed identity
\begin{equation}\label{eq:mixedcentral}
 (-1)^{i+j}\bs{g}_{i,j}
 +(-1)^{j+k}\bs{g}_{j,k}
 +(-1)^{k+i}\bs{g}_{k,i}=0.
\end{equation}
For example, the first outer coefficient is
\(\beta^{(h)}_{i+j+g,k}=(-1)^{u-i-j-g}\eta\);
the other two are analogous. Cancelling the common nonzero factor
\((-1)^{u-g}\eta\) yields \eqref{eq:mixedcentral}.

Put \(k=N-g-h-2r-1\), and suppose \(2\le k\le r-1\). Apply
\eqref{eq:mixedcentral} to the triple \((k,r,r+1)\). Since \(r\)
is the first active index on the \(g\)-diagonal,
\[
                    \bs{g}_{k,r}=\bs{g}_{k,r+1}=0,
\]
whereas \(\bs{g}_{r,r+1}=\as{g}_r\ne0\). This contradicts
\eqref{eq:mixedcentral}. Therefore \(k\le1\) or \(k\ge r\),
giving \eqref{eq:close} or \eqref{eq:far}, respectively.
\end{proof}

We refer to transitions satisfying \eqref{eq:close} as close
transitions and those satisfying \eqref{eq:far} as far transitions.
Since \(r\ge3\), the cases are disjoint.

The following lemma is the main new ingredient in passing from the
estimates on a single diagonal to the general (not necessarily
homogeneous) situation. Note that \(h\) in the lemma need not be the
record immediately following \(g\).
The preceding lemma considers Jacobi at the dimension where a
smaller shift first occurs. We now move one dimension further.
On that new diagonal the coefficients are no longer just alternating
signs: they are alternating signs multiplied by a linear factor.
Two neighboring triples of indices give incompatible values
unless yet another smaller shift occurs. This is the mechanism
behind the termination argument in Section~5.

\begin{lemma}\label{lem:extension}
Suppose that \(g\) becomes the smallest shift at
dimension \(N_{\rm old}=2r+1+g\), and remains the smallest shift up to and
including dimension \(N_0-1\). Thus no shift below \(g\) occurs with
output below \(N_0\).

Suppose that \(h<g\) becomes the smallest shift at dimension
\(N=2u+1+h\ge N_0\). Write
\[
                      N=3r+g+h+1+\delta.
\]
Here \(\delta\) measures the additional distance beyond the
lower bound in the far-transition case of Lemma~\ref{lem:dichotomy}.
Assume that
\begin{equation}\label{eq:ext1}
               0\le\delta\le r-4
\end{equation}
and
\begin{equation}\label{eq:ext2}
               2r+g+3+2\delta<N_0.
\end{equation}
If \(n\ge N+1\), then the smallest shift in the quotient of dimension
\(N+1\) is strictly smaller than \(h\).
\end{lemma}

\begin{proof}
Suppose by way of contradiction that \(h\) remains the smallest shift
in dimension \(N+1\), and work in that quotient.

Since \(h\) first appeared at dimension \(N=2u+1+h\), the only
active index on the \(h\)-diagonal in this quotient is \(u\)
(the next possible adjacent coefficient would have output
\(N+2\)). Writing \(\eta=\as{h}_u\ne0\), we get from
\eqref{eq:binom}, for all \(a,b\ge2\) with \(a+b=2u+2\),
\begin{equation}\label{eq:hnext}
                   \bs{h}_{a,b}=(-1)^{u-a}(u-a+1)\eta.
\end{equation}
For \(a<b\), this follows since the relevant binomial coefficient
is \(\binom{u+1-a}{u-a}=u+1-a\). The case \(a=b=u+1\) is zero
on both sides, and the formula for \(a>b\) follows by antisymmetry.

On the older \(g\)-diagonal, \(r\) is the first active index.
Consequently,
\begin{equation}\label{eq:vanishg}
                      \bs{g}_{a,b}=0\quad(a+b\le2r),
\end{equation}
and
\begin{equation}\label{eq:nonzerog}
                      \bs{g}_{a,b}\ne0\quad(a+b=2r+1)
\end{equation}
(for inputs at least 2). Both assertions follow directly from
\eqref{eq:binom}.

For convenience set \(C_{a,b}=(-1)^a\bs{g}_{a,b}\). Equation
\eqref{eq:diff} can then be written
\begin{equation}\label{eq:signed}
                         C_{a,b+1}=C_{a,b}+C_{a+1,b}.
\end{equation}

Consider a triple \((a,b,c)\) of indices at least 2 with
\[
                 a+b+c=N+1-g-h=3r+2+\delta
\]
such that each of its pair sums, increased by \(g-1\), is less than
\(N_0\). At the output \(N+1\) in the Jacobi identity for this
triple, no inner bracket of shift below \(g\) can contribute:
its output would be below \(N_0\). An inner bracket of shift above
\(g\) would require an outer shift below \(h\), which is
impossible. Thus the relevant part of Jacobi involves just an inner
bracket of shift \(g\) and an outer bracket of shift \(h\).

Suppose additionally that \(a+b\le2r\). The inner bracket on this
pair vanishes by \eqref{eq:vanishg}, and on substituting
\eqref{eq:hnext} for the outer coefficients of the remaining terms,
we get
\begin{equation}\label{eq:weighted}
                      (u-a+1)C_{b,c}=(u-b+1)C_{a,c}.
\end{equation}
For clarity, the two nonzero-pair terms before cancelling the signs
are
\[
 -\bs{g}_{b,c}(-1)^{u-a}(u-a+1)\eta
 +\bs{g}_{a,c}(-1)^{u-b}(u-b+1)\eta.
\]
This proves \eqref{eq:weighted}.

We now choose two related triples. Put
\[
                     i=r-2-\delta,\qquad k=r+2+\delta.
\]
By \eqref{eq:ext1}, all the indices in the triples
\((i+1,k-1,k)\) and \((i,k-1,k+1)\) are at least 2.
Both triples have sum \(3r+2+\delta\), and their pair sums are at
most \(2k=2r+4+2\delta\). Thus \eqref{eq:ext2} gives the required
upper bound on the pair sums. Moreover,
\[
                (i+1)+(k-1)=2r,\qquad i+k-1=2r-1.
\]
Hence \eqref{eq:weighted} is applicable to both triples and gives
\begin{align}
 (u-i)C_{k-1,k}&=(u-k+2)C_{i+1,k},\label{eq:firstpair}\\
 (u-i+1)C_{k-1,k+1}&=(u-k+2)C_{i,k+1}.\label{eq:secondpair}
\end{align}
By \eqref{eq:signed},
\[
 C_{k-1,k+1}=C_{k-1,k}+C_{k,k}=C_{k-1,k}.
\]
Also \(i+k=2r\), so \(C_{i,k}=0\) by \eqref{eq:vanishg}, and
\[
                    C_{i,k+1}=C_{i+1,k}.
\]
Consequently the right hand sides of \eqref{eq:firstpair} and
\eqref{eq:secondpair} are equal and the left hand sides differ
by \(C_{k-1,k}\). We get \(C_{k-1,k}=0\) and hence
\[
                       (u-k+2)C_{i+1,k}=0.
\]
But \((i+1)+k=2r+1\), so \(C_{i+1,k}\ne0\) by
\eqref{eq:nonzerog}. Finally, since \(2u=3r+g+\delta\),
\[
                   u-k+2=\frac{r+g-\delta}{2}.
\]
This is a positive integer less than \(p\) by \eqref{eq:ext1}
and \(u\le n\le p\). We have the desired contradiction.
\end{proof}

\begin{remark}
In particular, Lemma~\ref{lem:extension} requires no restriction on
the higher shifts. Its proof excludes their contributions to the two
chosen Jacobi coefficients by comparing the available output degrees.
This is the reason for using both an old minimum shift and a newly
occurring one in the same argument.
\end{remark}

\section{A dimension bound and the proof of Theorem~\ref{thm:lie}}

We now combine Corollary~\ref{cor:dimension} with
Lemmas~\ref{lem:dichotomy} and~\ref{lem:extension}.
The strategy is as follows. Between records, the dimension bound
from Section~3 applies. Close transitions increase the dimension
by only a bounded additive amount. A far transition that starts
sufficiently late nearly terminates the algebra: thereafter the
minimum must drop at every dimension, which is possible only
a bounded number of times. Thus the ratio between the full
dimension and the dimension of the first record is bounded by
a polynomial in the number of distinct tail commutator ideals.
The desired logarithmic bound will then follow from the
commutator inclusion in Definition~\ref{def:L}. First suppose that
the first record of \(L\) occurs at an active index at least 3. Then
this also holds for all subsequent records: if a smaller minimum
shift \(h\) occurred at index 2, its record dimension \(5+h\)
would be smaller than the preceding record dimension.

Put
\[
 A=N_1,\qquad H=g_1,
\]
and let \(U\ge\max\{2,s(L)\}\) be an integer. In particular,
\(H\le A\). For the next two results set
\begin{equation}\label{eq:Bdef}
 B=2U(H+U^2+U+1),\qquad P=4B+6.
\end{equation}
For reference, the notation used in the remainder of this section is:
\[
\begin{array}{c|l}
 n & \text{dimension of the algebra under consideration}\\
 N_j,g_j,r_j & \text{dimension, shift and active index of record }j\\
 A=N_1 & \text{dimension of the first record}\\
 H=g_1 & \text{shift of the first record}\\
 U & \text{upper bound for }s(L)\text{ (at least 2)}\\
 B & \text{uniform bound for the error in the dimension estimate}\\
 P & \text{threshold for a far transition to force termination}
\end{array}
\]
Notice that \(U\) also bounds the number of records and \(H\)
bounds all their shifts. The constants \(B\) and \(P\) are chosen
for convenience rather than optimized.

\begin{lemma}\label{lem:termination}
Suppose that there is a far transition from an old record at index
\(r\ge P\), and let \(N_0\) be the dimension at which the new smaller
shift first occurs. Then \(n\le N_0+U\).
\end{lemma}

\begin{proof}
Let \(g\) and \(h_0\) be the two successive minimum shifts in this
transition. Since it is far, we have
\[
                 N_0=3r+g+h_0+1+\delta_0
                 \quad\text{with }\delta_0\ge0.
\]
Apply Corollary~\ref{cor:dimension} to the quotient of dimension
\(N_0-1\), where \(g\) is still the smallest shift and \(r\) is
active. This gives
\[
 N_0-1\le3r+2g+\tfrac32(U-1)(g+U^2+U+1).
\]
As \(g\le H\), it follows that
\begin{equation}\label{eq:delta0}
 \delta_0\le g-h_0+\tfrac32(U-1)(g+U^2+U+1)\le B.
\end{equation}

Suppose now that \(n>N_0+U\). We will show by induction that each of
the dimensions \(N_0,N_0+1,\ldots,N_0+U\) is a new record,
contradicting \eqref{eq:records}.

Suppose that a new shift \(h_j\) first occurs in dimension
\(N=N_0+j\), for \(0\le j<U\). The original shift \(g\) had
remained the smallest shift until dimension \(N_0-1\). In the
notation of Lemma~\ref{lem:extension}, using this same shift \(g\),
we have
\[
 \delta=N-3r-g-h_j-1=\delta_0+j+h_0-h_j.
\]
Hence \(0\le\delta\le B+U+H\le2B\). Since \(r\ge4B+6\), this
gives \(0\le\delta\le r-4\). Furthermore,
\[
 2r+g+3+2\delta\le2r+g+3+4B
 \le3r+g-3<N_0.
\]
The two conditions in Lemma~\ref{lem:extension} are therefore
satisfied: the new dimension is close enough to the lower bound
for a far transition, and the relevant older coefficients have
output before \(N_0\). The lemma forces a still smaller
shift to first occur in dimension \(N_0+j+1\). This completes the
induction and gives the desired contradiction.
\end{proof}

\begin{proposition}\label{prop:compression}
Suppose the first record of \(L\in\Lp\) occurs at an active index at
least 3. With the notation above,
\[
                             n\le120U^3 A.
\]
\end{proposition}

\begin{proof}
Let \(N_j,N_{j+1}\) be the dimensions of two successive records, and
let \(r_j\) be the active index at \(N_j\). Consider the following
cases.

If \(r_j<P\), Corollary~\ref{cor:dimension} applied in dimension
\(N_{j+1}-1\) implies
\begin{align*}
 N_{j+1}&\le3r_j+2H+B+1\\
         &\le3P+2H+B+1\le16B.
\end{align*}
The last inequality follows from \eqref{eq:Bdef}, since \(H\le B\)
and \(B\ge19\).

If the transition is close, Lemma~\ref{lem:dichotomy} implies
\[
                     N_{j+1}\le N_j+H+1.
\]
Finally, if it is far and \(r_j\ge P\), by
Lemma~\ref{lem:termination} we have
\[
                      n\le N_{j+1}+U.
\]
In this case, applying Corollary~\ref{cor:dimension} once more in
dimension \(N_{j+1}-1\) and using \(N_j=2r_j+1+g_j\), we get
\begin{align*}
 N_{j+1}&\le3r_j+2g_j+\tfrac32(U-1)(g_j+U^2+U+1)+1\\
         &\le\tfrac32N_j+B.
\end{align*}

By \eqref{eq:records} there are at most \(U\) records altogether.
Hence up to the first far transition with \(r_j\ge P\) (if there
is one) all the record dimensions satisfy
\[
           N_j\le\max\{A,16B\}+U(H+1)\le A+17B,
\]
using the bounds for the first two cases. At such a far transition
we can thus bound \(n\) by
\[
                   n\le\tfrac32(A+17B)+B+U.
\]
If there is no such far transition, then the same bound follows
from Corollary~\ref{cor:dimension} applied to \(L\) at the active
index of its last record. Since \(U\le B\), we obtain in either
case
\[
                   n\le\tfrac32 A+\tfrac{55}{2}B.
\]
But \(A\ge1\), \(H\le A\), and \(U\ge2\), so
\[
                  \frac BA\le2U(U^2+U+2)\le4U^3.
\]
The desired bound now follows from
\(n/A\le3/2+110U^3\le120U^3\).
\end{proof}

We can now prove Theorem~\ref{thm:lie}. The initial-record
hypothesis in Proposition~\ref{prop:compression} can be removed
without too much loss.

\begin{proof}[Proof of Theorem~\ref{thm:lie}]
Let \(L\in\Lp\), and put \(U=s(L)\). We may assume \(L\) is
nonabelian. Consider the successive maximal-class subalgebras
\[
                 M_t=\langle e_1,e_t,\ldots,e_n\rangle
                 \quad(2\le t\le n)
\]
with their reindexed adapted bases.

As long as \(L_t'\ne0\) and the first record of \(M_t\) occurs
at its first adjacent index (index 2 in the reindexed basis),
we have \(L_t'>L_{t+1}'\). Indeed, if the earliest output of a
nonzero bracket in \(L_t'\) were also attained by an adjacent bracket
at a later index, the latter would have a smaller shift and would
determine the first record of \(M_t\) instead.

There are at most \(s(L)-2\) strict drops in the sequence
\(L_2',L_3',\ldots,L_n'\), since \(L_1'\) is distinct from
every ideal in this sequence. Starting at \(t=2\), each
increment of \(t\) uses one of these strict drops. Hence we
must stop at some \(t\le2+(s(L)-2)=U\) for which either
\(L_t\) is abelian or the first record of \(M=M_t\) occurs at
an active index at least 3. (Since \(L\) is nonabelian, \(U\ge2\).)

In the first case, since \(L^{(j)}\subseteq L_{2^j}\) for \(j\ge1\)
by \eqref{eq:tails}, we see that
\(\dl(L)\le\lceil\log_2 t\rceil+1\), which suffices.

In the second case, let \(A\) be the dimension of the first record
of \(M\) and \(n_M\) its dimension. We have \(s(M)\le U\) by
the observations in Section~2. Proposition~\ref{prop:compression}
therefore gives
\[
                         n_M/A\le120U^3.
\]
Recall that \(M_2'=M_A\), by the definition of the first record,
and so
\[
                    M^{(2)}=M_3'\subseteq M_A.
\]
By \eqref{eq:tails}, \(M^{(2+j)}\subseteq M_{2^jA}\) for
\(j\ge0\). Each derived step doubles the lower bound on
the index. Thus the derived algebra is zero once \(2^j A>n_M\).
Taking \(j=\lfloor\log_2(n_M/A)\rfloor+1\), we obtain
\[
 \dl(M)\le3+\log_2(n_M/A)
        \le3+3\log_2 U+\log_2 120.
\]
But \(L^{(\lceil\log_2 t\rceil)}\subseteq L_t\subseteq M\),
so
\begin{align*}
 \dl(L)&\le\lceil\log_2 t\rceil+\dl(M)\\
       &\le4\log_2 U+4+\log_2 120\\
       &\le4\log_2 U+11.
\end{align*}
This is the desired bound.
\end{proof}

\section{Proof of Theorem~\ref{thm:group}}

For convenience we give the last reduction explicitly. As mentioned
in Section~2, if \(Q\in\Cp\) is normally monomial, its corresponding
Lie algebra \(L\in\Lp\) satisfies \eqref{eq:lazard}. By
Theorem~\ref{thm:lie}, therefore,
\begin{equation}\label{eq:Cpbound}
                       \dl(Q)\le4\log_2 |\cd(Q)|+11.
\end{equation}

Let now \(G\) be an arbitrary normally monomial \(p\)-group of maximal
class. We can suppose that \(\dl(G)\ge4\), as otherwise the
result is immediate. The reduction in the proof of
\cite[Corollary~17]{BW} yields a quotient \(Q\in\Cp\) with
\(\dl(G)\le\dl(Q)+3\). More precisely, if \(\cl(G)<p\), the
quotient \(G/Z(G)\), where \(Z(G)=\gamma_{n-1}(G)\) and
\(|G|=p^n\), has exponent \(p\) and positive degree of
commutativity, as used explicitly in the proof of
\cite[Corollary~3.12(c)]{KRT}. (The group \(G\) itself need
not have exponent \(p\).)
Thus we may take \(Q=G/Z(G)\in\Cp\), with a loss of at most
1 in derived length.
If \(\cl(G)\ge p\), take \(Q=G/G^p\); the proof in
\cite{BW} gives \(Q\in\Cp\) and \(\dl(G^p)\le3\) for
\(\dl(G)\ge4\).

Quotients of normally monomial groups are normally monomial:
if an irreducible character of \(G/K\) is inflated to \(G\)
and written as \(\lambda^G\), where \(\lambda\) is linear on
a normal subgroup \(H\), then its kernel contains \(K\).
The kernel of \(\lambda^G\) is contained in \(H\) and in
the kernel of \(\lambda\). Thus \(K\le H\), and \(\lambda\)
descends to a linear character of the normal subgroup \(H/K\)
of \(G/K\). Moreover,
\(\cd(Q)\subseteq\cd(G)\). Thus \eqref{eq:Cpbound} gives
\[
 \dl(G)\le\dl(Q)+3\le4\log_2 |\cd(G)|+14.
\]
This proves Theorem~\ref{thm:group}. \qed

\medskip
We have made no attempt to optimize the constants in the bound. The
argument shows more generally the dimension compression in
Proposition~\ref{prop:compression}, which does not make any assumption
about the character theory of the corresponding group. It would be
interesting to see whether the methods of Sections~3 and~4 can be
extended beyond maximal class.

\begin{center}
    \textbf{Acknowledgement}
\end{center}
The author was supported by a grant from the Simons Foundation (SFI-MPS-TSM-00014153 to Thomas M. Keller).

\clearpage
\section*{AI statement}

The problem considered here arose from the author's earlier joint
work with Dustin Ragan and Geoffrey T.~Tims and was pursued further
in the papers and note cited above. The author formulated the goal
of proving a logarithmic bound for normally monomial \(p\)-groups
of maximal class. In an extended interaction with ChatGpt Sol 6.2, 
the author directed the
investigation and the AI system developed new proof
arguments and created a draft, which was edited by the author. All arguments and computations were subsequently checked by the author, who takes full responsibility for the content of this paper.

\end{document}